\documentclass[12pt,reqno]{article}

\usepackage[usenames]{color}
\usepackage{amssymb}
\usepackage{amsmath}
\usepackage{amsthm}
\usepackage{amsfonts}
\usepackage{amscd}
\usepackage{graphicx}
\usepackage{float}
\usepackage{bm}
\usepackage{booktabs,array,microtype,fancyhdr,titlesec,xcolor}

\definecolor{ink}{RGB}{22,49,72}
\definecolor{teal}{RGB}{0,100,99}
\definecolor{rulegray}{RGB}{146,171,180}
\usepackage[colorlinks=true,linkcolor=teal,citecolor=magenta,urlcolor=blue]{hyperref}
\newcommand{\Z}{\mathbb Z}
\newcommand{\F}{\mathbb F}
\newcommand{\one}{\mathbf{1}}

\newcommand{\colhead}[1]{{\color{teal}\sffamily\bfseries #1}}

\definecolor{webgreen}{rgb}{0,.5,0}
\definecolor{webbrown}{rgb}{.6,0,0}

\def\Enn{\mathbb{N}}
\def\Que{\mathbb{Q}}
\def \modd#1 #2{#1\ ({\rm mod}\ #2)}

\usepackage{fullpage}

\usepackage{graphics}
\usepackage{latexsym}
\usepackage{microtype}
\newcommand{\trans}{^{\mathsf T}}

\newcommand{\seqnum}[1]{\href{https://oeis.org/#1}{\rm \underline{#1}}}

\begin{document}

\theoremstyle{plain}
\newtheorem{theorem}{Theorem}
\newtheorem{corollary}[theorem]{Corollary}
\newtheorem{lemma}[theorem]{Lemma}
\newtheorem{proposition}[theorem]{Proposition}

\theoremstyle{definition}
\newtheorem{definition}[theorem]{Definition}
\newtheorem{example}[theorem]{Example}
\newtheorem{conjecture}[theorem]{Conjecture}

\theoremstyle{remark}
\newtheorem{remark}[theorem]{Remark}

\author{
Cora Shallit\\
Waterloo, ON \\
Canada \\
\and
Jeffrey Shallit\\
School of Computer Science\\
University of Waterloo\\
Waterloo, ON  N2L 3G1 \\
Canada\\
\href{mailto:shallit@uwaterloo.ca}{\tt shallit@uwaterloo.ca} }

\title{A sequence over an integer alphabet of size $8$ with all nonzero shifted Hankel determinants}

\maketitle

\begin{abstract}
We give a sequence over a set of $8$ positive integers where all shifted Hankel determinants are nonzero.  This is a generalization of Axel Thue's classic construction of an overlap-free sequence.  The associated formal Laurent series has its coefficients in the same
$8$-element set and achieves the optimal $t$-adic Littlewood constant.  In a postscript, we briefly sketch how to reduce $8$ to $7$.

A related problem is Grytczuk's problem, which asks how to label the
integer lattice $\mathbb{Z} \times \mathbb{Z}$ with a finite number of integers, such that every contiguous square submatrix has nonzero determinant.  
We solve this explicitly for four integers and indicate that a solution exists for
three integers.  Two integers do not suffice.
\end{abstract}

\section{Introduction}
\label{one}

In one of the foundational papers of combinatorics on words,
Axel Thue \cite{Thue:1912,Berstel:1995}
introduced the notions of overlap and overlap-free
sequence.  An {\it overlap} is a finite word of the form
$axaxa$, where $a$ is a single letter and $x$ is a possibly empty word.
For example, {\tt entente} is an overlap, with $a = {\tt e}$ and
$x = {\tt nt}$.
An infinite sequence (aka infinite word)
is said to be {\it overlap-free} if it contains
no overlap as a contiguous block inside it.
Thue proved that the Thue-Morse word ${\bf t} = t_0 t_1 t_2 \cdots =  0110100110010110 \cdots$,
defined by $t_0 = 0$, $t_{2n} = t_n$, and $t_{2n+1} = 1-t_n$, is overlap-free.
Since then, hundreds of papers have discussed the properties of the
sequence $\bf t$ and the overlap-free properties of words.

In April 2005, the second author
observed that one could define a generalization of 
the overlap-free property using Hankel matrices.  
The {\it Hankel determinant} $h_i(n)$ of order $n \geq 1$ and shift $i\geq 0$ of a sequence of integers (or real numbers, or complex numbers) ${\bf s} = (s(n))_{n \geq 0}$ is defined to be the determinant of the $n \times n$ {\it Hankel matrix} with
entry $s(i+r+c)$ in row $r$ and column $c$ for $0 \leq r,c < n$.
We say that the infinite sequence $\bf s$ is {\it zero-avoiding} if all of its
shifted Hankel determinants, for $i \geq 0$ and $n \geq 1$,
are nonzero.  The zero-avoiding property is a true generalization of
the overlap-free property, as the following proposition shows.

\begin{proposition}
Suppose ${\bf s} = (s(n))_{n \geq 0}$ is zero-avoiding. Then it is 
overlap-free.
\end{proposition}

\begin{proof}
Suppose, contrary to what we want to prove, that zero-avoiding
sequence ${\bf s}$ has an overlap
of the form $axaxa$ starting at $s(i)$.  Define $n = |axa|$, 
and consider the $n \times n$ Hankel matrix beginning at position
$i$ of ${\bf s}$.  Its first row is $axa$ and its last row is also
$axa$, so the determinant is zero, a contradiction.
\end{proof}

The second author popularized this problem in talks and in
\cite[Problem~43]{shallit}, among other places.

It is easy to verify, using backtracking, that every finite sequence of
length at least $15$, 
over an alphabet of two real numbers,  has some shifted Hankel determinant
equal to $0$.  Therefore there is no zero-avoiding infinite sequence
on two numbers.

In this paper we give an example of an infinite sequence over a finite
subset of $\Enn$ for which all shifted Hankel determinants are nonzero.
Our example is over an alphabet of $8$ positive integers,
\[
 \{431,434,437,438,444,445,448,451\}.
\]
Our construction draws on the work of Lunnon \cite{lunnon} on number
walls and on the paperfolding theorem of Adiceam and Badziahin
\cite[Theorems 1.1, 2.2]{ab}. For earlier results in small
characteristics see \cite{ANL,GR}.
For {\it real\/} alphabets, Cavalcante obtained an
example over an alphabet of size $3$,
by adding an irrational constant to the Dakota sequence \cite{dakota}.
We also talk briefly about an application to the $t$-adic
Littlewood conjecture.

\section{The sequence construction}

Let $\bm{\lambda}$ be the paperfolding sequence over
$\{-1,1\}$, given by
\begin{equation}
 \lambda_{2j}=(-1)^j,\qquad \lambda_{2j+1}=\lambda_j \qquad(j\geq0).
\label{lam}
\end{equation}
See \cite{Dekking&MendesFrance&vanderPoorten:1982} and
\seqnum{A034947} in the {\it On-Line Encyclopedia of Integer Sequences}
\cite{Sloane:2026}. Define two auxiliary sequences by
\begin{align}
 b_j&=\frac{\lambda_{j+1}+\lambda_{j+2}}2,\label{b1}\\
 c_{2j}&=(-1)^j,\qquad c_{2j+1}=(-1)^j b_j.\label{c1}
\end{align}
We form a signed sequence $\mathbf d$, then translate it to obtain
our sequence $\mathbf a$ of positive integers by setting
\begin{equation}\label{coding}
 d_j=7c_j+3c_{j+1},\qquad a_j=441+d_j .
\end{equation}
The first $16$ terms of $\mathbf d$ are
$$ 7, -3, -7, 3, 10, 4, -7, 3, 4, -10, -7, 3, 10, 4, -10, -4$$
and
the first $16$ terms of $\mathbf a$ are
\[
 448,438,434,444,451,445,434,444,445,431,434,444,451,445,431,437.
\]
Each pair $(c_j,c_{j+1})$ belongs to $\{-1,0,1\}^2$ and contains a
nonzero even-indexed term. The $8$ possible pairs give distinct
values of $d_j$ in $\{\pm3,\pm4,\pm7,\pm10\}$, and the prefix above
shows that all $8$ occur.

\section{The main result}
For a sequence ${\bf x}=(x_j)_{j\geq0}$, write
\[
 H_i^{\bf x}(n)=(x_{i+r+s})_{0\le r,s<n},\qquad
 h_i^{\bf x}(n)=\det H_i^{\bf x} (n),\qquad h_i^{\bf x}(0)=1.
\]
\begin{theorem}\label{thm:main}
The sequence $\mathbf a$ takes exactly $8$ positive integer values,
is $2$-automatic, and is zero-avoiding. More precisely, for every $n\geq1$,
\[
 h_i^{\bf a}(n)\not\equiv0\pmod9\quad(i\text{ even}),\qquad
 h_i^{\bf a} (n)\not\equiv0\pmod{49}\quad(i\text{ odd}).
\]
\end{theorem}
Since $441=9\cdot49$, the matrices $H_i^{\bf a}(n)$ and $H_i^{\bf d}(n)$ agree,
entry by entry, modulo both $9$ and $49$. It suffices to prove the
congruences for $\mathbf d$. We use the even shifts of $\mathbf c$
in both cases, shifting forward or backward by one position when needed.

\subsection{The paperfolding bound}
For a sequence $x$ write $(Tx)_j=x_{j+1}$. If
$Q(X)=\sum_{r=0}^d q_rX^r$, then $Q(T)$ is a linear combination
of shifts. In particular,
\[
 (Q(T)\bm{\lambda})_j=\sum_{r=0}^d q_r\lambda_{j+r}.
\]
We use the following consequence of the paperfolding theorem of
Adiceam and Badziahin \cite[Theorems~1.1 and~2.2, with \(P(t)=t\)]{ab}.
Over \(\F_p\), for \(p\equiv3\pmod4\) prime and each fixed \(s\ge1\),
four consecutive orders of \(h_s^{\bm{\lambda}}\) cannot all vanish.
Indeed, for $P(t)=t$ the constant in their Theorem~1.1 is $2^{-4}$.
By their Theorem~2.2 the maximal run of vanishing orders is therefore
$4-1=3$. Their Laurent series begins with $\lambda_1t^{-1}$, which
explains the restriction $s\geq1$.

\begin{lemma}\label{lem:double}
If $p \equiv \mod{3} {4}$ and \(0\ne Q\in\F_p[X]\) has degree \(d\) and
\(X^2-1\mid Q\), the sequence \(Q(T)\bm{\lambda}\) cannot vanish at \(d\)
consecutive positions starting at \(s\ge1\).
\end{lemma}
\begin{proof}
Suppose there are \(L\ge d\) such zeros. Since
\[
 (Q(T^2)\bm{\lambda})_{2j}=(-1)^jQ(-1)=0,\qquad
 (Q(T^2)\bm{\lambda})_{2j+1}=(Q(T)\bm{\lambda})_j,
\]
\(Q(X^2)\) gives \(2L+1\) consecutive zeros starting at \(2s\).
It is again divisible by \(X^2-1\), because \(Q(1)=0\).
After three doublings a nonzero polynomial of degree \(8d\)
gives \(8L+7\) consecutive zeros starting at \(8s\).
For each \(m=8d+1,\ldots,8d+4\), pad its coefficient vector with
trailing zeros to length \(m\). If $w$ is the resulting vector, entry $r$ of
$H_{8s}^{\bm{\lambda}}(m)w$ is $(Q(T^8)\bm{\lambda})_{8s+r}$ for $0\le r<m$.
All these entries vanish since $m\le8L+7$. Thus each of the four
matrices has a nonzero vector in its kernel, a contradiction.
\end{proof}

\subsection{Determinants at even shifts}
\begin{proposition}\label{prop:base}
For every \(k,m\ge0\), the even-order determinants \(h_{2k}^{\bf c}(2m)\)
are nonzero modulo every prime \(p\equiv3\pmod4\).
The odd-order determinants satisfy the integer identity
\[
 h_{2k}^{\bf c}(2m+1)=(-1)^{k+m}\bigl(h_k^{(T-1){\bf b}}(m)\bigr)^2
 \qquad(m\ge0).
\]
\end{proposition}
\begin{proof}
For even order \(2m\), \(m\ge1\), put \(M=H_k^{\bf b}(m)\) over \(\F_p\),
let \(\one\) be the column of \(m\) ones, and let \(J=\one\one\trans\) be the \(m\)-by-\(m\) all-ones matrix.
If \(Mv=0\) and \(\one\trans v=0\) for some \(v\ne0\), the polynomial
\[
   Q(X)=(1+X)\sum_{r=0}^{m-1}v_rX^r
\]
is divisible by \(X^2-1\) and has degree at most \(m\).
The entries of \(2Mv\) give \(m\) consecutive zeros of \(Q(T)\bm{\lambda}\)
starting at \(k+1\), contrary to Lemma~\ref{lem:double}.
Thus \(\ker M\cap\one^\perp=\{0\}\).

Consequently \(f(z)=\det(M+zJ)\) is a nonzero polynomial of degree
at most one. The degree bound follows by multilinearity, since any two columns of \(J\) coincide. If \(M\) is
invertible, \(f(0)\ne0\). Otherwise \(\ker M\) is spanned by a vector
\(v\) with \(\one\trans v\ne0\). If \((M+J)x=0\), left multiplication
by \(v\trans\) gives \(\one\trans x=0\), and then \(Mx=0\) forces
\(x=0\). Hence \(f(1)\ne0\) in this case.

Order the rows and columns of \(H_{2k}^{\bf c}(2m)\) by parity. Multiply the
rows and columns numbered \(r=0,\ldots,m-1\) within each parity group by
\((-1)^r\). Up to the scalar \((-1)^k\), the resulting matrix is
\(\bigl(\begin{smallmatrix}J&M\\M&-J\end{smallmatrix}\bigr)\).
Swapping the two block columns gives
\(\bigl(\begin{smallmatrix}M&J\\-J&M\end{smallmatrix}\bigr)\).
For \(\omega^2=-1\) in \(\F_{p^2}\), the complementary subspaces
\(\{(x,\omega x)\}\) and \(\{(x,-\omega x)\}\) give
\[
 h_{2k}^{\bf c}(2m)=(-1)^m f(\omega)f(-\omega)\ne0
 \quad\text{in }\F_p ,
\]
since \(\omega\notin\F_p\).

For odd order use the same parity ordering over the integers. The two
groups now have sizes \(m+1\) and \(m\). After removing the scalar
\((-1)^k\), the matrix is
\[
 \begin{pmatrix}J_{m+1}&B\\B\trans&-J_m\end{pmatrix},
 \qquad B=(b_{k+r+s})_{0\le r\le m,\ 0\le s<m}.
\]
Here \(J_d\) is the \(d\)-by-\(d\) all-ones matrix.
Let \(\one_{m+1}\) denote the column of \(m+1\) ones. Put
\(K=[\,\one_{m+1}\mid B\,]\) and \(U=\operatorname{diag}(K,I_m)\).
The displayed block matrix factors as
\[
 U\begin{pmatrix}1&0&0\\0&0&I_m\\0&I_m&-J_m\end{pmatrix}U\trans .
\]
The middle factor has determinant \((-1)^m\). Subtracting each preceding
row of \(K\) from the next, in descending row order, gives
\(\det K=h_k^{(T-1){\bf b}}(m)\). Restoring the scalar proves the identity,
also valid for \(m=0\).
\end{proof}

The sequence in the square has a familiar interpretation. With
$P_j=(\lambda_j-\lambda_{j+2})/2$, a shift of Lunnon's Pagoda sequence
\cite{lunnon} (see \seqnum{A301849}), we have
$((T-1)b)_j=-P_{j+1}$. Only the square in the identity above will be needed.

\subsection{Lifting a singular determinant by one shift}
\begin{lemma}\label{lem:lift}
Let \(s\ge0\) and \(n\ge1\), let \(x\) be an integer sequence, and let \(M=H_s^{\bf{x}}(n)\) have determinant
divisible by \(p^2\), where \(p\) is prime. Assume \(u,v\) are integers
with \(p\nmid uv\).
\begin{enumerate}
\item If \(H_s^{\bf x}(n-1)\) and \(H_s^{\bf x}(n+1)\) are invertible modulo \(p\),
then \(\det(uM+pvH_{s+1}^{\bf x}(n))\) is divisible by \(p\) exactly once.
\item If \(s\ge2\) and \(H_{s+2}^{\bf x} (n-1)\) and \(H_{s-2}^{\bf x}(n+1)\) are
invertible modulo \(p\), the same holds for
\(\det(uM+pvH_{s-1}^{\bf x}(n))\).
\end{enumerate}
\end{lemma}
\begin{proof}
Work modulo $p$. In either case $M$ is singular and has an invertible
minor of order $n-1$, so its kernel has dimension one.
Consider the first case.
Choose a kernel vector \(w\ne0\). Its last entry \(w_{n-1}\) is nonzero
by invertibility of the leading order-\((n-1)\) minor. Write
\(R_j=\sum_{t=0}^{n-1}x_{s+j+t}w_t\). Then \(R_0=\cdots=R_{n-1}=0\),
whereas \(R_n\ne0\), since otherwise \((w,0)\) would be in the kernel
of \(H_s^{\bf x}(n+1)\). With \(N=H_{s+1}^{\bf x}(n)\), we get
\(w\trans Nw=w_{n-1}R_n\ne0\).

In the second case the trailing order-\((n-1)\) minor gives \(w_0\ne0\).
Here
\[
 H_{s-2}^{\bf x}(n+1)\begin{pmatrix}0\\w\end{pmatrix}
   =(R_{-1},R_0,\ldots,R_{n-1})\trans,
\]
so invertibility gives \(R_{-1}\ne0\). For \(N=H_{s-1}^{\bf x}(n)\) we get
\(w\trans Nw=w_0R_{-1}\ne0\).

In either case symmetry and corank one give
\(\operatorname{adj}(M)=\gamma ww\trans\) over \(\F_p\) for some
\(\gamma\ne0\). Hence \(\operatorname{tr}(\operatorname{adj}(M)N)\)
is nonzero modulo \(p\). Returning to the integers, the determinant expansion
\[
 \det(uM+pvN)\equiv u^n\det M+
   pv u^{n-1}\operatorname{tr}\bigl(\operatorname{adj}(M)N\bigr)
   \pmod {p^2}
\]
proves both assertions.
\end{proof}

\begin{proof}[Proof of the congruences in Theorem~\ref{thm:main}]
For even \(i\), take \(p=3\) and \(M=H_i^{\bf c}(n)\). We have
\(H_i^{\bf d}(n)=7M+3H_{i+1}^{\bf c}(n)\).
If \(\det M\) is a unit modulo \(3\), so is \(h_i^{\bf d}(n)\).
Otherwise Proposition~\ref{prop:base} forces \(n\) to be odd, and its
signed-square identity gives \(9\mid\det M\).
The two even orders \(n-1,n+1\) at shift \(i\) are units modulo \(3\).
Lemma~\ref{lem:lift}(1) gives \(3\mid h_i^{\bf d}(n)\) and \(9\nmid h_i^{\bf d}(n)\).

For odd \(i\), take \(p=7\) and \(s=i+1\), an even integer at least \(2\).
Now \(H_i^{\bf d}(n)=3H_s^{\bf c}(n)+7H_{s-1}^{\bf c}(n)\). If \(h_s^{\bf c}(n)\) is a unit
modulo \(7\), so is \(h_i^{\bf d}(n)\). Otherwise \(n\) is odd and
\(49\mid h_s^{\bf c}(n)\) by the signed-square identity. The even orders
\(n-1,n+1\) at the even shifts \(s+2,s-2\), respectively, are units
modulo \(7\). Lemma~\ref{lem:lift}(2) gives \(7\mid h_i^{\bf d}(n)\) and
\(49\nmid h_i^{\bf d}(n)\).
The same congruences hold for $\mathbf a$ by \eqref{coding}.
\end{proof}

\subsection{An automaton for \texorpdfstring{$\mathbf a$}{a}}\label{automaton}
\label{autom}

\begin{figure}[htb]
\begin{center}
\includegraphics[width=6.5in]{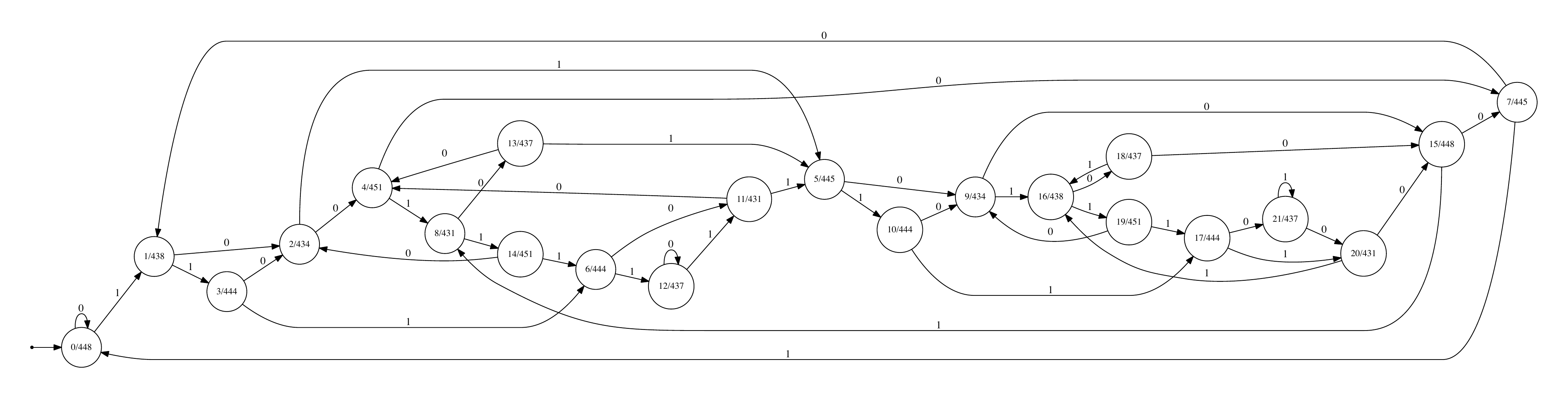}
\end{center}
\caption{The $2$-automaton computing $\bf a$.}
\label{aut}
\end{figure}

To complete the proof of Theorem~\ref{thm:main}, we give a deterministic
finite automaton with output that reads the base-$2$ expansion of $n$
most significant digit first and returns $a_n$.
It is depicted in Figure~\ref{aut}.

After reading a prefix of value $n$, the state is
\[
 R(n)=(n\bmod 2,\lambda_n,\lambda_{n+1},\lambda_{n+2},c_n,c_{n+1}).
\]
Write $q=(h,x,y,z,g,g')$, set $e=1-2h$ and $v=e(y+z)/2$, and define
\begin{align*}
 \delta_0(q)&=(0,e,x,-e,e,v),\\
 \delta_1(q)&=(1,x,-e,y,v,-e),\\
 o(q)&=441+7g+3g'.
\end{align*}
The initial state is $R(0)=(0,1,1,-1,1,0)$. If $q=R(n)$, then
\begin{align*}
 (\lambda_{2n},\lambda_{2n+1},\lambda_{2n+2},\lambda_{2n+3})
   &=(e,x,-e,y),\\
 (c_{2n},c_{2n+1},c_{2n+2})&=(e,v,-e).
\end{align*}
Taking the appropriate consecutive entries gives
$\delta_d(R(n))=R(2n+d)$ for $d\in\{0,1\}$. The empty word has value
zero, and appending $d$ replaces $n$ by $2n+d$. Induction on the word
length proves the state formula, and \eqref{coding} gives $o(R(n))=a_n$.
Leading zeros do not change the result.

\begin{table}[htb]
\centering\small
\setlength{\tabcolsep}{6pt}
\begin{tabular}{rr|rrrrrr|rr|r}
\hline
$q$ & $n$ & $h$ & $x$ & $y$ & $z$ & $g$ & $g'$ &
$\delta_0$ & $\delta_1$ & $o$\\ \hline
$0$ & $0$ & $0$ & $1$ & $1$ & $-1$ & $1$ & $0$ & $0$ & $1$ & $448$\\
$1$ & $1$ & $1$ & $1$ & $-1$ & $1$ & $0$ & $-1$ & $2$ & $3$ & $438$\\
$2$ & $2$ & $0$ & $-1$ & $1$ & $1$ & $-1$ & $0$ & $4$ & $5$ & $434$\\
$3$ & $3$ & $1$ & $1$ & $1$ & $-1$ & $0$ & $1$ & $2$ & $6$ & $444$\\
$4$ & $4$ & $0$ & $1$ & $-1$ & $-1$ & $1$ & $1$ & $7$ & $8$ & $451$\\
$5$ & $5$ & $1$ & $-1$ & $-1$ & $1$ & $1$ & $-1$ & $9$ & $10$ & $445$\\
$6$ & $7$ & $1$ & $1$ & $1$ & $1$ & $0$ & $1$ & $11$ & $12$ & $444$\\
$7$ & $8$ & $0$ & $1$ & $1$ & $-1$ & $1$ & $-1$ & $0$ & $1$ & $445$\\
$8$ & $9$ & $1$ & $1$ & $-1$ & $-1$ & $-1$ & $-1$ & $13$ & $14$ & $431$\\
$9$ & $10$ & $0$ & $-1$ & $-1$ & $1$ & $-1$ & $0$ & $15$ & $16$ & $434$\\
$10$ & $11$ & $1$ & $-1$ & $1$ & $-1$ & $0$ & $1$ & $9$ & $17$ & $444$\\
$11$ & $14$ & $0$ & $-1$ & $1$ & $1$ & $-1$ & $-1$ & $4$ & $5$ & $431$\\
$12$ & $15$ & $1$ & $1$ & $1$ & $1$ & $-1$ & $1$ & $11$ & $12$ & $437$\\
$13$ & $18$ & $0$ & $-1$ & $1$ & $1$ & $-1$ & $1$ & $4$ & $5$ & $437$\\
$14$ & $19$ & $1$ & $1$ & $1$ & $-1$ & $1$ & $1$ & $2$ & $6$ & $451$\\
$15$ & $20$ & $0$ & $1$ & $-1$ & $-1$ & $1$ & $0$ & $7$ & $8$ & $448$\\
$16$ & $21$ & $1$ & $-1$ & $-1$ & $-1$ & $0$ & $-1$ & $18$ & $19$ & $438$\\
$17$ & $23$ & $1$ & $-1$ & $1$ & $1$ & $0$ & $1$ & $20$ & $21$ & $444$\\
$18$ & $42$ & $0$ & $-1$ & $-1$ & $1$ & $-1$ & $1$ & $15$ & $16$ & $437$\\
$19$ & $43$ & $1$ & $-1$ & $1$ & $-1$ & $1$ & $1$ & $9$ & $17$ & $451$\\
$20$ & $46$ & $0$ & $-1$ & $-1$ & $1$ & $-1$ & $-1$ & $15$ & $16$ & $431$\\
$21$ & $47$ & $1$ & $-1$ & $1$ & $1$ & $-1$ & $1$ & $20$ & $21$ & $437$\\
\hline
\end{tabular}
\caption{The $22$-state automaton for $\mathbf a$. State $0$ is initial.
The binary expansion of $n$ reaches the state in the first column.}
\label{tab:states}
\end{table}

Table~\ref{tab:states} lists the reachable states. The two transition
columns show closure, and the second column gives a witness for each row.
In fact the automaton is minimal. The outputs after the suffixes
$\varepsilon,0,00$ are $a_n,a_{2n},a_{4n}$. Since the coding of
adjacent pairs in \eqref{coding} is injective, these recover, respectively,
\[
 (g,g'),\qquad (e,v),\qquad (1,(x-e)/2).
\]
Thus we know $h$, $x$ and $y+z=2ev$. If $h=0$, then $z=-x$.
If $h=1$, then $y=c_{n+1}=g'$ since $n+1$ is even.
In either case the whole tuple is determined. Hence every two distinct
states are distinguished by at least one of these suffixes.
This completes the proof of Theorem~\ref{thm:main}.

\subsection{Repetitions}
\label{repe}

The automaton in Table~\ref{tab:states} can be used to investigate
repetitions with {\tt Walnut} \cite{Shallit:2024}. 

\begin{proposition}
The sequence $\mathbf a$ is squarefree. For $n\ge6$ it has no factor
of period $n$ and length $2n-3$. For infinitely many $n$ it 
has a factor of period $n$ and length $2n-4$.
\end{proposition}

\begin{proof}
We can prove both of these using the $22$-state automaton and the
{\tt Walnut} theorem prover, as follows:
\begin{verbatim}
def claim0 "Ei,n n>=1 & Au (u>=i & u<i+n) => H8[u]=H8[u+n]":
def claim1 "Ei,n n>=6 & Au (u>=i & u<i+n-3) => H8[u]=H8[u+n]":
def claim2 "An Ei,m (m>n) & Au (u>=i & u<i+m-4) => H8[u]=H8[u+m]":
\end{verbatim}
The first two claims return {\tt FALSE}, while the last returns
{\tt TRUE}.  See \cite{Shallit:2024} for more about {\tt Walnut}.
\end{proof}

\section{What remains to be done}
\label{four}

It remains to determine the optimal size of the alphabet to get
zero-avoiding sequences.  In this paper,
we have shown there is an example on
$8$ letters, and we observed above that at least $3$ letters are needed.

Empirically it seems that $3$ letters might suffice.
The second author found, empirically, that the morphism
$1 \rightarrow 12113$, $2 \rightarrow 21131$, $3 \rightarrow
23132$ has a fixed point, starting with $1$, that seems like it might be
zero-avoiding.  Indeed, we have checked that the Hankel determinants
$h_i(n)$ are nonzero for all $i,n$ with $i+n \leq 20000 $ and for
all $i$ with $n \leq 4000$.  

Another candidate, found by the second author, is the fixed point of the morphism $1 \rightarrow 12$,
$2 \rightarrow 23$,
$3 \rightarrow 14$,
$4 \rightarrow 32$
starting with $1$.  Again, it has been checked
for all $i,n$ with $i+n \leq 20000 $ and for
all $i$ with $n \leq 4000$.

\section{Application to the \texorpdfstring{$t$}{t}-adic Littlewood conjecture}

Our result has an application to the $t$-adic Littlewood conjecture
of de Mathan and Teuli\'e \cite{MT}.
For related work over fields of power series see \cite{BM,ANL}.
Consider the formal Laurent series based on $\mathbf a$ and defined by
$$ \Theta(t) := \sum_{j \geq 0} a_j t^{-j-1} = 448 t^{-1} + 438 t^{-2} + 434 t^{-3} + \cdots.$$
The Littlewood constant of $\Theta(t)$ is defined to be
\[
 C_t(\Theta):=\inf_{0\ne Q\in\Que[t]}
 |Q|\,|Q|_t\,|\langle Q\Theta\rangle|,
\] 
where $\langle G\rangle=\sum_{j<0}g_jt^j$ is the fractional part
of $G=\sum_{j\le m}g_jt^j$. We use $|G|=2^m$ if $g_m\ne0$,
$|0|=0$, and $|Q|_t=2^{-\operatorname{ord}_t Q}$, with
$\operatorname{ord}_t Q$ the least exponent occurring in $Q$.
\begin{corollary}
The formal series $\Theta(t)$ has integer coefficients that
lie in a set of size $8$, and furthermore $C_t(\Theta) = 1/2$.
\end{corollary}

\begin{proof}
Write $Q=t^s\sum_{j=0}^d q_jt^j$, with $q_0q_d\ne0$.
The first $d+1$ negative-power coefficients of $Q\Theta$ form
$H_s^{\mathbf a}(d+1)(q_0,\ldots,q_d)^T$. Nonsingularity of this
Hankel matrix gives
$|\langle Q\Theta\rangle|\geq2^{-d-1}$, while
$|Q||Q|_t=2^d$. Equality follows by taking $Q=1$.
\end{proof}

For every Laurent series $G$, taking $Q=1$ gives $C_t(G)\le 1/2$.
In particular, the formal series
$\sum_{j \geq 0} a_j t^{-j-1}$ has (1)
positive integer coefficients that
lie in a finite set and (2) achieves the
maximum possible $t$-adic Littlewood 
constant. It seems that an example satisfying both conditions
simultaneously was not known previously.

\section{Postscript:  A zero-avoiding sequence on $7$ positive integers}

The number $8$ can be reduced to $7$, and proved using similar techniques.
For $r \geq 0$ define
\[
 (A_{4r},A_{4r+1},A_{4r+2},A_{4r+3})=
 \begin{cases}
 (169,169,117,32),  & \text{if $r$ is even and $\lambda_{r+1}=1$;}\\
 (323,271,326,326), & \text{if $r$ is even and $\lambda_{r+1}=-1$;}\\
 (169,169,271,323), & \text{if $r$ is odd and $\lambda_{r+1}=1$;}\\
 (323,271,117,23),  & \text{if $r$ is odd and $\lambda_{r+1}=-1$.}
 \end{cases}
\]
Then $(A_i)_{i \geq 0}$ is zero-avoiding over the alphabet
$\{23, 32, 117, 169,271, 323, 326 \}$.  The details will appear 
in a future paper.

\section{Postscript:  Grytczuk's problem}

In 2022, Jarek Grytczuk \cite{Gryt} proposed the problem of whether it is
possible to label the infinite lattice $\mathbb{Z} \times \mathbb{Z}$ with
$1$, $2$, or $3$ in such a way that every contiguous square submatrix 
has determinant zero.  Later, in e-mail to the second author on
January 9 2023, he suggested that even two numbers might suffice.
That is not the case, as the following result shows:

\begin{proposition}
Every $10\times 7$ matrix over a commutative ring has a contiguous square 
submatrix
with determinant $0$.
\end{proposition}

\begin{proof}
Determinants can be computed in a division-free way---for example, by
expansion by minors.  Conduct
a simple breadth-first search, generating matrices with $7$ columns
over two indeterminants, $x$ and $y$, row by row,
and discarding a candidate if any of its contiguous square submatrices has
determinant in $x$ and $y$
that is identically $0$.  It finds $128$ possibilities of $1$ row,
$1114$ of $2$ rows, $864$ of $3$ rows,
$392$ of $4$ rows, $160$ of $5$ rows,
$128$ of $6$ rows, $104$ of $7$ rows,
$80$ of $8$ rows, $32$ of $9$ rows, and $0$ of $10$ rows.
As an explicit example, the matrix
$$ \left[ \begin{array}{ccccccc} 
x&x&x&x&y&y&x\\
 x&y&x&y&y&x&y\\
 x&x&y&y&x&y&x\\
 x&y&y&x&y&x&x\\
 y&y&x&y&x&x&y\\
 y&x&y&x&x&y&y\\
 x&y&x&x&y&y&x\\
 y&x&x&y&y&x&y\\
 x&x&y&y&x&y&y
 \end{array}
 \right] $$
has all square submatrix determinants nonzero, but it is not possible
to append a tenth row without forming a $0$ determinant.
\end{proof}

However, we claim that, for three numbers,
the answer to Grytczuk's problem
is positive. So far the constructions produced by LLM's under
our direction are opaque and only provide an existence proof,
not an explicit construction.
We hope to produce a human-readable version in the near future.

In the meantime, we give a relatively short and simple explicit description
of an example over {\it four\/} integers.

Extend the domain of the
paperfolding sequence $(\lambda_m)_{m \geq 0}$ to all of $\Z$
by setting $\lambda_{-1}=1$ and using the same recurrence as in
Eq.~\eqref{lam}.
For each $k\in\Z$, define two consecutive terms of a sequence $b$ by
\begin{equation}\label{eq:b}
 (b_{2k},b_{2k+1})=(-1)^k
 \begin{cases}
  (5,2),  &\text{if }\lambda_{k+1}=1;\\
  (2,-5), &\text{if }\lambda_{k+1}=-1 .
 \end{cases}
\end{equation}
For example, $(b_0,\ldots,b_7)=(5,2,-2,5,5,2,-5,-2)$.
In row $i$ we use a shift of $b$, reversing the sign when $i$ is odd.

\begin{theorem}[Four labels suffice]\label{thm:main2}
For $i,j\in\Z$, define
\begin{equation}\label{eq:A}
  A_{i,j}=2206+441(-1)^i b_{i+j}.
\end{equation}
Then the set of labels is $\{1,1324,3088,4411\}$ and $D_n(I,J)\ne0$ for all
$I,J\in\Z$ and $n\ge1$.
\end{theorem}

The scale $441=9\cdot49$ lets us work modulo $9$ or $49$ according to
the parity of $I+J$. Adding $2206=5\cdot441+1$ makes the least label $1$.

\setlength{\intextsep}{7pt}
\begin{table}[!ht]
\centering
\fontsize{9.3}{11.1}\selectfont
\setlength{\tabcolsep}{0pt}
\renewcommand{\arraystretch}{1.13}
\begin{tabular*}{\linewidth}{@{\extracolsep{\fill}}>{\color{teal}\bfseries\sffamily}r*{15}{r}@{}}
\toprule
$i\backslash j$ & \colhead{0} & \colhead{1} & \colhead{2} & \colhead{3} & \colhead{4} & \colhead{5} & \colhead{6} & \colhead{7} & \colhead{8} & \colhead{9} & \colhead{10} & \colhead{11} & \colhead{12} & \colhead{13} & \colhead{14}\\
\midrule
0 & 4411 & 3088 & 1324 & 4411 & 4411 & 3088 & 1 & 1324 & 3088 & 1 & 1324 & 4411 & 4411 & 3088 & 1 \\
1 & 1324 & 3088 & 1 & 1 & 1324 & 4411 & 3088 & 1324 & 4411 & 3088 & 1 & 1 & 1324 & 4411 & 3088 \\
2 & 1324 & 4411 & 4411 & 3088 & 1 & 1324 & 3088 & 1 & 1324 & 4411 & 4411 & 3088 & 1 & 1324 & 4411 \\
3 & 1 & 1 & 1324 & 4411 & 3088 & 1324 & 4411 & 3088 & 1 & 1 & 1324 & 4411 & 3088 & 1 & 1324 \\
4 & 4411 & 3088 & 1 & 1324 & 3088 & 1 & 1324 & 4411 & 4411 & 3088 & 1 & 1324 & 4411 & 3088 & 1324 \\
\addlinespace[3pt]
5 & 1324 & 4411 & 3088 & 1324 & 4411 & 3088 & 1 & 1 & 1324 & 4411 & 3088 & 1 & 1324 & 3088 & 1 \\
6 & 1 & 1324 & 3088 & 1 & 1324 & 4411 & 4411 & 3088 & 1 & 1324 & 4411 & 3088 & 1324 & 4411 & 3088 \\
7 & 3088 & 1324 & 4411 & 3088 & 1 & 1 & 1324 & 4411 & 3088 & 1 & 1324 & 3088 & 1 & 1324 & 4411 \\
8 & 3088 & 1 & 1324 & 4411 & 4411 & 3088 & 1 & 1324 & 4411 & 3088 & 1324 & 4411 & 3088 & 1 & 1 \\
9 & 4411 & 3088 & 1 & 1 & 1324 & 4411 & 3088 & 1 & 1324 & 3088 & 1 & 1324 & 4411 & 4411 & 3088 \\
\addlinespace[3pt]
10 & 1324 & 4411 & 4411 & 3088 & 1 & 1324 & 4411 & 3088 & 1324 & 4411 & 3088 & 1 & 1 & 1324 & 3088 \\
11 & 1 & 1 & 1324 & 4411 & 3088 & 1 & 1324 & 3088 & 1 & 1324 & 4411 & 4411 & 3088 & 1324 & 4411 \\
12 & 4411 & 3088 & 1 & 1324 & 4411 & 3088 & 1324 & 4411 & 3088 & 1 & 1 & 1324 & 3088 & 1 & 1324 \\
13 & 1324 & 4411 & 3088 & 1 & 1324 & 3088 & 1 & 1324 & 4411 & 4411 & 3088 & 1324 & 4411 & 3088 & 1 \\
14 & 1 & 1324 & 4411 & 3088 & 1324 & 4411 & 3088 & 1 & 1 & 1324 & 3088 & 1 & 1324 & 4411 & 4411 \\
\bottomrule
\end{tabular*}
\caption{The entries $A_{i,j}$ for $0\le i,j<15$. Rows are indexed by $i$.}\label{tab:grid}
\end{table}

\subsection{Why the construction works}\label{sec:proof}
Define
\[
 \Delta B_{i,j}=(B_{i+1,j+1}-B_{i+1,j})-(B_{i,j+1}-B_{i,j}).
\]
Set $d_s=b_s-b_{s+2}$ for $s\in\Z$. In $\Delta A_{i,j}$ the two terms
involving $b_{i+j+1}$ cancel, leaving a multiple of $d_{i+j}$.

A \emph{Hankel matrix} has entries depending only on the sum of the row
and column indices. For a sequence $z$, starting index $s$ (the \emph{shift}) and order $m\ge1$,
we use the following notation, with the empty determinant set to $1$.
\[
 H_s^z(m)=(z_{s+r+t})_{0\le r,t<m},\qquad h_s^z(m)=\det H_s^z(m),\qquad h_s^z(0)=1 .
\]

\begin{lemma}[Reduction by one order]\label{lem:reduction}
Fix $I,J\in\Z$ and $n\ge1$. Put $s=I+J$ and
$\varepsilon=\prod_{r=0}^{n-2}(-1)^{I+r}$, where an empty product is $1$.
Then $D_n(I,J)$ is divisible by $441^{n-1}$, and its integer quotient satisfies
\begin{equation}\label{eq:red}
 \frac{D_n(I,J)}{441^{\,n-1}}\equiv\varepsilon\,h_s^d(n-1)\pmod{441}.
\end{equation}
\end{lemma}
\begin{proof}
From bottom to top, subtract the preceding row from each row except the first. This cancels
$2206$ below the first row. Divide the changed rows by $441$ to get an integer
matrix with determinant $D_n(I,J)/441^{n-1}$. From right to left, subtract the preceding column from each column except the first.

Since $2206\equiv1\pmod{441}$, the first row is now $(1,0,\ldots,0)$ modulo
$441$. Index the lower right block by $0\le r,t<n-1$ and put
$i=I+r$, $j=J+t$, $v=i+j$. The resulting entry is
\[
 \frac{\Delta A_{i,j}}{441}
 =(-1)^i(b_v+b_{v+1}-b_{v+1}-b_{v+2})
 =(-1)^{I+r}d_{s+r+t}.
\]
Expanding along the first row modulo $441$ and removing the row signs
gives \eqref{eq:red}, also for $n=1$.
\end{proof}

\begin{lemma}[The Hankel congruences]\label{lem:hankel}
For $s\in\Z$, let $p_s=3$ if $s$ is even and $p_s=7$ if $s$ is odd.
For every $m\ge0$, we have
\begin{equation}\label{eq:prime}
 h_s^d(m)\not\equiv0\pmod{p_s^2}.
\end{equation}
\end{lemma}
\begin{proof}
The case $m=0$ is immediate. For $k\in\Z$, define
\begin{equation}\label{eq:c}
 x_k=\frac{\lambda_{k+1}+\lambda_{k+2}}2,\qquad
 c_{2k}=(-1)^k,\qquad c_{2k+1}=(-1)^k x_k .
\end{equation}
By \eqref{eq:b}, $2b_{2k}=(-1)^k(7+3\lambda_{k+1})$ and
$2b_{2k+1}=(-1)^k(7\lambda_{k+1}-3)$. Subtracting at distance two gives
\[
 d_{2k}=(-1)^k(7+3x_k),\qquad d_{2k+1}=(-1)^k(7x_k-3),
 \qquad d_s=7c_s+3c_{s+1}.
\]
Our Theorem~\ref{thm:main} above proves \eqref{eq:prime}
for the sequence $441+d_s$. The same holds for $d$ because $9$ and $49$
divide $441$. 

For $s<0$, consider the finitely many signs $\lambda_j$ used by the matrix.
If $j+1=2^a u$ with $u$ odd and $L\ge a+2$, then $u+2^{L-a}\equiv u\pmod4$,
so $\lambda_{j+2^L}=\lambda_j$. Also $\lambda_{2^L-1}=1=\lambda_{-1}$.
Choose $L\ge1$ large enough for all these signs and for $s+2^{L+1}\ge0$.
Replacing $s$ by $s+2^{L+1}$ adds $2^L$ to each $k$ in \eqref{eq:c}.
It preserves every sign and parity, copying the matrix to a nonnegative shift.
\end{proof}

\begin{proof}[Proof of Theorem~\ref{thm:main2}]
All four possible values $\pm2,\pm5$ of $(-1)^i b_{i+j}$ occur in row zero
at columns $0,1,2,6$, giving the stated labels. Put $s=I+J$.
Since $p_s^2\mid441$, Lemmas~\ref{lem:reduction} and~\ref{lem:hankel} show
that the quotient in \eqref{eq:red} is nonzero modulo $p_s^2$.
Thus $D_n(I,J)\ne0$.
\end{proof}

\section{Computing an entry with a finite automaton}\label{sec:dfa}
A \emph{deterministic finite automaton with output} (DFAO) has finitely
many states, each with an output. From an initial state it follows a unique
transition for each symbol, then returns the final state's output.
A state is \emph{reachable} if some input leads to it from the initial state.

For $i,j\ge0$, pad the shorter binary expansion on the left with zeros.
Read pairs $(a,b)$ of row and column digits together, most significant first.

\subsection{What a state remembers}
Let $i,j$ now denote the values of the prefixes, meaning the digits read
so far, and put $s=i+j$. The next pair $(a,b)$ changes $s$ to $2s+a+b$.
To keep track of the needed signs, define
\begin{equation}\label{eq:q}
 Q(i,j)=\bigl((-1)^s,\lambda_s,\lambda_{s+1},\lambda_{s+2},(-1)^i b_s\bigr)
        =(r,x,y,z,w).
\end{equation}
Set $E(t)=(7+3t)/2$ and $O(t)=(7t-3)/2$ for $t=\pm1$. Start in
$Q(0,0)=(1,1,1,-1,5)$ and output $2206+441w$. Use the transition function $\delta$ given by
\begin{equation}\label{eq:trans}
\begin{array}{c@{\qquad}l}
\toprule
 (a,b)&\delta((r,x,y,z,w),(a,b))\\
\midrule
 (0,0)&(1,r,x,-r,rE(y))\\
 (0,1)&(-1,x,-r,y,rO(y))\\
 (1,0)&(-1,x,-r,y,-rO(y))\\
 (1,1)&(1,-r,y,r,rE(z))\\
\bottomrule
\end{array}
\end{equation}

\begin{proposition}[Correctness]\label{prop:dfa}
After reading prefixes representing $i,j$, the machine is in state $Q(i,j)$
and outputs $A_{i,j}$. Common leading zeros do not change the output.
\end{proposition}
\begin{proof}
The five consecutive signs beginning at $2s$
are $(r,x,-r,y,r)$. Taking the three signs starting at offset $a+b$
gives the middle coordinates in \eqref{eq:trans}. The new row sign is
$(-1)^a$. By \eqref{eq:b}, the three possible sequence terms are
\[
 b_{2s}=rE(y),\qquad b_{2s+1}=rO(y),\qquad b_{2s+2}=-rE(z).
\]
In the last case $a=b=1$, so the new row sign cancels the minus sign.
Thus $\delta(Q(i,j),(a,b))=Q(2i+a,2j+b)$. Induction from $Q(0,0)$
gives the claim by \eqref{eq:A}. The pair $(0,0)$ fixes $Q(0,0)$.
\end{proof}

\begin{proposition}[State count]\label{prop:count}
The automaton is \emph{minimal}, meaning that its $32$ states are all necessary.
\end{proposition}
\begin{proof}
Let $(t,u,v)=((-1)^k,\lambda_k,\lambda_{k+1})$. For $s=2k$ and $2k+1$,
in that order, the tuples are
\[
 (1,t,u,-t,\pm E(v))\qquad\text{and}\qquad(-1,u,-t,v,\pm O(v)).
\]
The values $k=1,2,3,4,5,8,10,11$ give all eight triples of signs.
Taking $i=0,1$ with $j=s-i$ realizes both choices of $\pm$, giving
$16$ distinct tuples of each form.

The present output determines $w$. The output after $(0,0)$ reveals $r,y$
from the sign and magnitude of $rE(y)$. Similarly, $(1,1)$ reveals $z$,
and two $(0,0)$ pairs reveal $x$. Thus different tuples give different
outputs for some continuation, possibly empty, and cannot be merged.
\end{proof}

\subsection{The Walnut file}
The file \texttt{LATTICE.txt} uses the header \texttt{msd\_2 msd\_2}.
Place it in Walnut's \texttt{Word Automata Library}. The expression
\texttt{LATTICE[i][j]} then denotes $A_{i,j}$ for nonnegative coordinates
\cite{Shallit:2024}. Table~\ref{tab:dfa} uses the same numbering as the file.
Here $ab$ denotes the pair $(a,b)$. To reproduce the numbering, start
with state $0$. Process states in numerical order, giving each new state
the next unused number as you follow $00,01,10,11$ in that order.

\begin{table}[ht]
\centering
\caption{Outputs and destination states. In each pair, the first digit is the row bit.}
\label{tab:dfa}
\smallskip
\small
\renewcommand{\arraystretch}{1.06}
\setlength{\tabcolsep}{0pt}
\begin{tabular*}{0.467\linewidth}{@{\extracolsep{\fill}}>{\bfseries\sffamily\color{teal}}r r r r r r@{}}
\toprule
$q$ & \colhead{Output} & $00$ & $01$ & $10$ & $11$\\
\midrule
0 & 4411 & 0 & 1 & 2 & 3 \\
1 & 3088 & 4 & 5 & 6 & 7 \\
2 & 1324 & 4 & 5 & 6 & 7 \\
3 & 3088 & 8 & 9 & 10 & 11 \\
\addlinespace[2pt]
4 & 1324 & 8 & 9 & 10 & 11 \\
5 & 4411 & 12 & 13 & 14 & 15 \\
6 & 1 & 12 & 13 & 14 & 15 \\
7 & 1 & 16 & 17 & 18 & 19 \\
\addlinespace[2pt]
8 & 4411 & 16 & 17 & 18 & 19 \\
9 & 3088 & 20 & 21 & 22 & 7 \\
10 & 1324 & 20 & 21 & 22 & 7 \\
11 & 4411 & 8 & 9 & 10 & 11 \\
\addlinespace[2pt]
12 & 1 & 8 & 9 & 10 & 11 \\
13 & 1324 & 12 & 13 & 14 & 23 \\
14 & 3088 & 12 & 13 & 14 & 23 \\
15 & 1324 & 0 & 1 & 2 & 3 \\
\bottomrule
\end{tabular*}\hfill
\begin{tabular*}{0.467\linewidth}{@{\extracolsep{\fill}}>{\bfseries\sffamily\color{teal}}r r r r r r@{}}
\toprule
$q$ & \colhead{Output} & $00$ & $01$ & $10$ & $11$\\
\midrule
16 & 3088 & 0 & 1 & 2 & 3 \\
17 & 1 & 4 & 5 & 6 & 24 \\
18 & 4411 & 4 & 5 & 6 & 24 \\
19 & 3088 & 25 & 26 & 27 & 28 \\
\addlinespace[2pt]
20 & 1324 & 25 & 26 & 27 & 28 \\
21 & 4411 & 29 & 30 & 31 & 15 \\
22 & 1 & 29 & 30 & 31 & 15 \\
23 & 1 & 0 & 1 & 2 & 3 \\
\addlinespace[2pt]
24 & 1324 & 16 & 17 & 18 & 19 \\
25 & 3088 & 16 & 17 & 18 & 19 \\
26 & 1 & 20 & 21 & 22 & 24 \\
27 & 4411 & 20 & 21 & 22 & 24 \\
\addlinespace[2pt]
28 & 4411 & 25 & 26 & 27 & 28 \\
29 & 1 & 25 & 26 & 27 & 28 \\
30 & 1324 & 29 & 30 & 31 & 23 \\
31 & 3088 & 29 & 30 & 31 & 23 \\
\bottomrule
\end{tabular*}
\end{table}

\textbf{Example.} For $i=5$ and $j=3$, pair $101$ with $011$. The path
$0\xrightarrow{10}2\xrightarrow{01}5\xrightarrow{11}15$ gives $1324$,
as in Table~\ref{tab:grid}. Walnut returns \texttt{TRUE} for the command
\par\smallskip\hspace*{1.5em}\verb|eval latticecheck "LATTICE[5][3]=@1324";|

\subsection{All integer coordinates in base \texorpdfstring{$-2$}{-2}}
In base $-2$, a string of digits $d_m\cdots d_0$ with $d_k\in\{0,1\}$ represents
$\sum_{k=0}^m d_k(-2)^k$. Thus appending a digit $a$ to a prefix of value
$i$ gives $-2i+a$. Pad the shorter input on the left with zeros and again
read pairs of digits from left to right.

\begin{lemma}[Representation of integers]\label{lem:nega}
Every integer has a base-$(-2)$ expansion with digits $0,1$, unique up to
leading zeros.
\end{lemma}
\begin{proof}
For an integer $z$, its last digit must be the unique $d\in\{0,1\}$ of the
same parity as $z$. Remove that digit by replacing $z$ with $(d-z)/2$.
This decreases the absolute value when $|z|>1$. The remaining cases
$-1,0,1$ have expansions $11,0,1$, respectively. The procedure therefore
terminates, and the forced digits give uniqueness up to leading zeros.
\end{proof}

The second file, \texttt{LATTICEN.txt}, uses the Walnut header
\texttt{msd\_neg\_2 msd\_neg\_2}. For example, $-2=(010)_{-2}$ and
$3=(111)_{-2}$ give the path $0\xrightarrow{01}1\xrightarrow{11}7\xrightarrow{01}1$
and output $3088$. In Walnut the underscore denotes unary minus.
The following check returns \texttt{TRUE}.
\par\smallskip\hspace*{1.5em}\verb|eval negentry "?msd_neg_2 LATTICEN[_2][3]=@3088";|

\subsection{The transition rule in base \texorpdfstring{$-2$}{-2}}\label{sec:negative}
The digit pair $(a,b)$ now sends the sum $s=i+j$ to $-2s+a+b$.
The minus sign makes it useful to track paperfolding values near both
$s$ and $-s$. To simplify the indices, put
$f(t)=\lambda_{t-1}$ for $t\in\Z$. In particular, $f(0)=1$.
By Eq.~\eqref{lam}, for every integer $t$ we have
\begin{equation}\label{eq:f}
 f(2t)=f(t),\qquad f(2t+1)=(-1)^t.
\end{equation}

For prefixes of values $i,j$, put $r=(-1)^s$, $w=(-1)^i b_s$ and define
\begin{align*}
 U&=(\ell,m,n)=\bigl(f(s-1),f(s),f(s+1)\bigr),\\
 V&=(u,v,x,y)=\bigl(f(-s),f(1-s),f(2-s),f(3-s)\bigr).
\end{align*}
The state is $Q_-(i,j)=(r,U,V,w)$. Initially we have
$Q_-(0,0)=(1,(-1,1,1),(1,1,1,-1),5)$.
The output is $2206+441w$. For an input pair $(a,b)$, let $h=a+b$.
Using the functions $E,O$ from Section~\ref{sec:dfa}, define the next
state $(r',U',V',w')$ by the following table.
\begin{equation}\label{eq:negstep}
\begin{array}{c@{\quad}c@{\quad}c@{\quad}c@{\quad}c}
\toprule
 h & r' & U' & V' & w'\\
\midrule
 0& 1&(-r,u,r)&(m,r,n,-r)& rE(x)\\
 1&-1&(u,r,v)&(-r,m,r,n)&(-1)^a rO(x)\\
 2& 1&(r,v,-r)&(\ell,-r,m,r)&rE(y)\\
\bottomrule
\end{array}
\end{equation}

\begin{proposition}[Correctness in base $-2$]\label{prop:negative}
For every pair $i,j\in\Z$, the machine ends in state $Q_-(i,j)$ and
outputs $A_{i,j}$, regardless of common leading zeros.
\end{proposition}
\begin{proof}
Let $s'=-2s+h$. Then $r'=(-1)^h$. To compute $U'$, apply
\eqref{eq:f} at the three arguments $s'-1,s',s'+1$. To compute $V'$,
use the four arguments $-s',1-s',2-s',3-s'$. For instance, if $h=1$,
these evaluations give
\[
 U'=(f(-s),(-1)^{-s},f(1-s))=(u,r,v),\qquad
 V'=((-1)^{s-1},f(s),(-1)^s,f(s+1))=(-r,m,r,n).
\]
For $h=0$ or $2$ the same rule gives the other two rows.
The new row sign is $(-1)^a$. Using \eqref{eq:b} with $k=-s$ or $1-s$ gives
\[
 b_{-2s}=rE(x),\qquad b_{-2s+1}=rO(x),\qquad b_{-2s+2}=-rE(y).
\]
For $h=2$ we have $a=1$, so the minus signs cancel. The new state is
$Q_-(-2i+a,-2j+b)$. Since $00$ fixes $Q_-(0,0)$, induction and \eqref{eq:A} give the claim.
\end{proof}

\begin{proposition}[Number of states]\label{prop:negativecount}
The base-$(-2)$ automaton has $60$ reachable states and is minimal.
\end{proposition}
\begin{proof}
Start with $S_0=\{Q_-(0,0)\}$. Form $S_{k+1}$ from $S_k$ by adjoining
all four successors of each of its states. Applying \eqref{eq:negstep}
and retaining each tuple once gives
\[
 \begin{array}{c@{\qquad}rrrrrrrr}
 k&0&1&2&3&4&5&6&7\\ \midrule
 |S_k|&1&4&12&28&50&59&60&60
 \end{array}
\]
Thus $S_6=S_7$ contains all reachable states. The program
\texttt{lattice\_automata.py} reproduces the enumeration.

To distinguish states, the present output gives $w$. The outputs after
$00$ and $11$ determine $r,x,y$ from $rE(x)$ and $rE(y)$. We may therefore
recover $x$ in either successor. For $11$ and $00$ these values are $m$
and $n$, respectively. Recovering $m$ in the successors for $00$ and $11$
then gives $u$ and $v$. Finally $u$ after $11$ gives $\ell$. All coordinates
are determined by the outputs, so no two states can be merged.
\end{proof}

\section{How many distinct blocks occur?}\label{sec:complexity}
Let $P_A(n)$ be the number of different $n\times n$ blocks of $A$ as the
starting point $(I,J)$ ranges over $\Z^2$. 

\begin{theorem}\label{thm:count}
For positive integers $n$, the number of distinct blocks is given by
\[
\begin{array}{c@{\quad}rrrrrr@{\qquad}c}
\toprule
n&1&2&3&4&5&6&n\ge7\\ \midrule
P_A(n)&4&12&28&48&72&92&16n\\
\bottomrule
\end{array}
\]
\end{theorem}

\begin{proof}
A standard enumeration using {\tt Walnut}, using the automaton computed
previously.  We omit the details.
\end{proof}

\section*{Declaration of AI usage}

Much of this paper was written by ChatGPT 6.2 Astra.  It obtained an example
over an alphabet of size $24$, which was then improved by OpenAI Codex
to this example, over an alphabet of size $8$.  Then ChatGPT 6.2 Astra
found a related construction over an alphabet of size $7$.
We added some additional material, especially in Sections~\ref{one},
\ref{four}, and Subsection~\ref{repe}.  A Lean formalization of the
construction, together with the other supplementary files mentioned
in this article,
is available at \url{https://cs.uwaterloo.ca/~shallit/papers.html} .


\begin{thebibliography}{99}

\bibitem{ab}
F.~Adiceam and D.~Badziahin, On the \(P(t)\)-adic Littlewood conjecture in characteristics \(\ell\equiv3\pmod4\),
\emph{Advances in Mathematics} \textbf{503} (2026), article 111213.

\bibitem{ANL}
F. Adiceam, E. Nesharim, and F. Lunnon.
\newblock On the $t$-adic Littlewood conjecture.
\newblock {\it Duke Math. J.} {\bf 170} (10) (2021) 2371--2419.

\bibitem{Berstel:1995}
J.~Berstel.
\newblock {\em Axel {Thue's} Papers on Repetitions in Words: a Translation}.
\newblock Number~20 in Publications du Laboratoire de Combinatoire et
  d'Informatique {Math\'ematique}. Universit\'e du Qu\'ebec \`a Montr\'eal,
  February 1995.

\bibitem{BM}
Y. Bugeaud and B. de Mathan.
\newblock On a mixed Littlewood conjecture in fields of power series.
\newblock {\it AIP Conference Proceedings}
{\bf 976} (2008), 19--30.

\bibitem{Dekking&MendesFrance&vanderPoorten:1982}
F.~M. Dekking, M.~{Mend\`es France}, and A.~J. van der Poorten.
\newblock Folds!
\newblock {\it Math. Intelligencer} {\bf 4} (1982) 130--138, 173--181, 190--195.\newblock Erratum, {\bf 5} (1983), 5.

\bibitem{GR}
S. Garrett and S. Robertson.
\newblock Counterexamples to the $p(t)$-adic Littlewood conjecture over
small finite fields.
\newblock {\it Math. Comp.} {\bf 95} (2026), 1961--1986.

\bibitem{Gryt}
J. Grytczuk.
\newblock The $1$-$2$-$3$ conjecture and related problems.
\newblock In {\it 9th Cracow Conference on Graph Theory},
June 5--10, 2022, Rytro, Poland.
\newblock Available at \url{https://www.9ccgt.agh.edu.pl/rytro2022/abstracts/2022/booklet.pdf}.

\bibitem{lunnon}
F.~Lunnon, The Pagoda sequence: a ramble through linear complexity, number walls, D0L sequences, finite state automata, and aperiodic tilings,
\emph{Electronic Proceedings in Theoretical Computer Science} \textbf{1} (2009), 130--148.
\href{https://doi.org/10.4204/EPTCS.1.13}{doi:10.4204/EPTCS.1.13}.

\bibitem{MT}
B. de Mathan and O. Teuli\'e.
\newblock Probl{\`e}mes diophantiens simultan{\'e}s.
\newblock {\it Monatshefte Math.} {\bf 143} (2004), 229--245.

\bibitem{Sloane:2026}
N. J. A. Sloane et al.
\newblock The On-Line Encyclopedia of Integer Sequences.
\newblock Available at \url{https://oeis.org}, 2026.

\bibitem{shallit}
J.~Shallit, On patterns and pattern avoidance, in
\emph{Mini-Workshop: Combinatorics on Words}, Oberwolfach Report 37/2010
(2010), Problems 43 and 44, pp.~2233--2234.
\href{https://doi.org/10.4171/OWR/2010/37}{doi:10.4171/OWR/2010/37}.

\bibitem{Shallit:2024}
J.~Shallit.
\newblock {\em The Logical Approach To Automatic Sequences: Exploring 
Combinatorics on Words with {\tt Walnut}}.
\newblock Vol. 482 of {\em London Math. Soc. 
Lecture Note Series}, Cambridge University Press, 2024.

\bibitem{dakota}
C.~de Souza Cavalcante.
\newblock A verified Dakota number-wall certificate for nonvanishing shifted Hankel determinants.
\newblock Preprint, version 2 (2026), available at
\url{https://doi.org/10.5281/zenodo.22253667}.

\bibitem{Thue:1912}
A.~Thue.
\newblock {\"Uber} die gegenseitige {Lage} gleicher {Teile} gewisser
{Zeichenreihen}.
\newblock {\em Norske vid. Selsk. Skr. Mat. Nat. Kl.} {\bf 1} (1912), 1--67.
\newblock Reprinted in {\it Selected Mathematical Papers of Axel Thue}, T.
Nagell, editor, Universitetsforlaget, Oslo, 1977, pp.~413--478.

\end{thebibliography}
\end{document}